\documentclass[reqno]{amsart}
\usepackage{graphicx} 
\numberwithin{equation}{section}
\usepackage{amsmath} 
\usepackage{amssymb}
\usepackage{amsthm}
\usepackage{color}
\usepackage{enumerate}
\theoremstyle{definition}
\newtheorem{thm}{Theorem}[section]
\newtheorem{prop}[thm]{Proposition}
\newtheorem*{rem1}{Remark}

\newtheorem{lemma}[thm]{Lemma}

\newtheorem{cor}[thm]{Corollary}

\usepackage{mathrsfs}

\newcommand{\indu}{T^{\return}}
\newcommand{\Fin}{\mathrm{Fin}}

\newcommand{\potential}{\phi}
\newcommand{\indupote}{\tilde \potential}

\newcommand{\edge}{E}

\newcommand{\shift}{\sigma}

\newcommand{\CMS}{E_A}
\newcommand{\return}{\rho}

\newcommand{\mingrowth}{\beta}

\newcommand{\CG}{(\text{CG}_{\mingrowth})}
\newcommand{\error}{\vartheta}
\newcommand{\T}{(\text{T}_{\mingrowth, \error})}
\newcommand{\W}{(\text{W}_{\mingrowth, \error})}

\newcommand{\Li}{\mathrm{Li}}
\newcommand{\Holderexponent}{\alpha}
\newcommand{\secondorder}{\mathfrak{w}_{\rho}}
\newcommand{\I}{\mathfrak{I}}
\newcommand{\Ly}{\mathfrak{L}}

\title[Pressure function for intermittent maps]{Asymptotic behavior of the pressure function for intermittent maps}
\author{Yuya Arima and Johannes Jaerisch}
\date{\today}

\address{Graduate School of Mathematics, Nagoya University,
Furocho, Chikusaku, Nagoya, 464-8602, JAPAN} 
\email{yuya.arima.c0@math.nagoya-u.ac.jp jaerisch@math.nagoya-u.ac.jp}


\begin{document}
\begin{abstract}
    In this paper, we study the pressure function for intermittent maps in the infinite-measure regime with Gibbs-Markov inducing structure. For such maps, we consider several tail conditions on the parabolic return times and establish the asymptotic behavior of the pressure function under each of these conditions.
We also obtain asymptotics for the variational spectrum and the variational rate function at zero.
These results are derived from our main theorem on the asymptotic behavior of the pressure function for countable Markov shifts equipped with an inducing time in the infinite-measure regime. To this end, we use the dynamical polylogarithm and its
associated Dirichlet series developed in \cite{AJ26}.
\end{abstract}

\maketitle

\section{Introduction}

Let $X$ be a compact metric space, let $f:X\to X$ be a
Borel measurable map, and let $\psi:X\to\mathbb{R}$ be a bounded
Borel measurable potential. 
We define the topological pressure $P(\psi)$ of $\psi$ by 
\[
P(\psi):=\sup\left\{h(\mu)+\int \psi d\mu: \mu\in M(f)\right\},
\]
where $M(f)$ denotes the set of $f$-invariant Borel probability measures and $h(\mu)$ denotes the measure-theoretic entropy of $\mu\in M(f)$ (see \cite{walters2000introduction}).
The topological pressure of $\psi$ plays a central role in thermodynamic formalism and has been extensively studied by many authors for a wide variety of dynamical systems. In particular, the pressure function $q\mapsto P(q\psi)$ has a wide range of applications, including limit theorems, the study of large deviation rate functions, and multifractal analysis (see, for example, \cite{SarigCMP, Kiferlargedeviation, Pesinbook}).

Ruelle \cite{Ruellebook} showed that if the dynamical system $(f,X)$ is a topologically transitive
subshift of finite type and the potential $\psi$ is
H\"older continuous, then the pressure function
$t\mapsto P(t\psi)$ is real-analytic. This result enables us to establish the real analyticity of the pressure function for a wide class of hyperbolic dynamical systems and H\"older continuous potentials $\psi$.

However, for intermittent maps, it is known that the pressure function may fail to be real-analytic even for H\"older continuous potentials, exhibiting phase transitions.
To illustrate this phenomenon, we consider a typical example
of an intermittent map studied by Liverani, Saussol, and
Vaienti \cite{LSV}, together with its geometric potential.
For $\alpha>0$, we define the map $T_\alpha:[0,1]\rightarrow [0,1]$ by 
\begin{align*}
T_\alpha(x)=
\begin{cases}
x+2^\alpha x^{1+\alpha}, & x\in[0,1/2],\\[1mm]
2x-1, & x\in(1/2,1]
\end{cases}
\end{align*}
and the geometric pressure function $P_\alpha(t):\mathbb{R}\rightarrow \mathbb{R}$ by 
\[
P_\alpha(t):=P(-t\log |T_\alpha'|).
\]
It is known (see, for example,
\cite{kessebohmer2004multifractaltobeappdated}) that
for each $\alpha>0$, the geometric pressure function
$P_\alpha$ is real-analytic and strictly decreasing
on $(-\infty,1)$. However, we have $P_\alpha(t)=0$
for all $t\geq 1$. In particular, for each $\alpha>0$,
$P_\alpha$ is not real-analytic at $t=1$. It is therefore natural to investigate the asymptotic behavior of $P_\alpha(t)$ as $t\nearrow 1$.

The key to understanding this asymptotic behavior is the
unique (up to multiplication by a positive constant)
$\sigma$-finite, ergodic, conservative, $T_\alpha$-invariant
Borel measure $\mu_\alpha$ that is absolutely continuous with respect
to Lebesgue measure on $[0,1]$; see Thaler
\cite{Thaler, Thaler1983}. More precisely, the asymptotic behavior of
$\mu_\alpha(\{\return_\alpha>n\})$ as $n\to\infty$ plays a crucial role. Here, $\rho_\alpha:(1/2,1]\to\mathbb{N}\cup\{\infty\}$
denotes the first return time to $(1/2,1]$, defined by
\[
\rho_\alpha(x):=\inf\{n\in\mathbb{N}:
T_\alpha^n(x)\in(1/2,1]\}.
\]
It is known that for each $\alpha>0$, there exists
a constant $c_\alpha>0$ such that, as $n\to\infty$,
\begin{align}\label{eq asymptotic return intro}
\mu_\alpha(\{\return_\alpha>n\})\sim c_\alpha n^{-\beta},
\end{align}
where $\beta:=1/\alpha$ (see \cite{Thaler1983}). In particular, the series
\[
\sum_{n=1}^\infty\mu_\alpha(\{\return_\alpha>n\})
\]
converges if and only if $\beta>1$. This gives a necessary and sufficient condition for $\mu_\alpha$ to be finite. Motivated by this observation, in this paper, we refer to
the case $\beta>1$ as the finite regime and
the case $0<\beta\leq 1$ as the infinite regime. 

In the case $\beta>1$, it is known that the pressure
function $P_\alpha$ is not differentiable at $t=1$,
but its left-hand derivative at $t=1$ is given by
$-{\int\log|T_\alpha'|\,d\mu_\alpha}
/{\mu_\alpha([0,1])}$ (see \cite{kessebohmer2004multifractaltobeappdated}). Thus, in this case, the asymptotic behavior of $P_\alpha(t)$ as $t\nearrow 1$ is well understood.

In the case $0<\beta\leq 1$,  the geometric pressure function
$P_\alpha$ is differentiable at $t=1$. In particular, since its left-hand derivative at $t=1$ is zero, a finer analysis of its asymptotic behavior is required. This line of research was initiated by Lopes \cite{Lopes}.
More recently, in the case $0<\beta<1$, Bruin, Terhesiu,
and Todd \cite{BruinTerhesiuTodd} obtained a detailed
description of the asymptotic behavior of the pressure
function for a class of maps that includes $T_\alpha$.
However, to obtain a detailed description of the
asymptotic behavior of the pressure function, Bruin,
Terhesiu, and Todd \cite{BruinTerhesiuTodd} impose
strong assumptions on the asymptotic expansion
of the tail probability (see \cite[(H1)(b)]{BruinTerhesiuTodd}). In particular, the assumptions on the asymptotic expansion of the tail probability include technical conditions on the error term (e.g., bounded variation). Although these conditions can be verified for $T_\alpha$, they are not easy to verify in general.

In this paper, we consider several conditions on the
asymptotic expansion of the tail probability and
establish the asymptotic behavior of the pressure
function under each of these conditions.
We achieve this by extending the methods developed in
\cite{AJ26} for the case corresponding to $\beta=1$.
As an application, we determine the asymptotic behavior of the
variational spectrum and the variational rate function at zero
(see Corollary~\ref{cor:IL} and Theorem~\ref{thm application}).

\subsection{Main result for countable Markov shifts}\label{sec Main results for CMS}\label{sec1}
A function $\return: \CMS \rightarrow \mathbb{N}$ is called an inducing time if for each $\tau\in \edge$ the function $\return |_{[\tau]}$ is constant.  An inducing time 
$
\rho:E\to\mathbb{N}
$
is said to have  bounded multiplicity if 
\[
\sup_{n\in\mathbb{N}}\#\left(\rho^{-1}(n)\right)<\infty
\]
 and if there exists $N_\return\in \mathbb{N}$ such that for all $n\ge N_\return$ we have 
 \[
 \{\return=n\}\neq \emptyset.
 \]
We extend $\rho$ to $E_{A}$ by $\rho(\tau):=\rho(\tau_{0})$.
We denote by $P$ the topological pressure with respect to $(\CMS, \shift)$, as  defined in  \eqref{eq def pressure}.

Let $\psi:\CMS\rightarrow\mathbb{R}$ be H\"older continuous on cylinders.
We consider the following conditions.
\begin{itemize}
\item[(N)] The potential $-\psi$ is normalised so that $P(-\psi)=0$. 
\item[(UE)] There exists $N\in\mathbb{N}$ such that 
\[
\inf\sum^{N-1}_{k=0}\psi\circ\shift^{k}>0.
\]
\item[(CG$_\beta$)]  Let $0<\beta\leq 1$. There exists a function
$\xi:E_A\to(0,\infty)$ such that
\[
\#\xi(E_A)<\infty,
\]
$\xi|_{[\tau]}$ is constant for every $\tau\in E$,
\[
\psi=(1+\xi)\log\rho+O(1),
\]
and, for all sufficiently large $n$,
\[
\min\{\xi(\tau):\rho(\tau)=n\}=\beta.
\]
\end{itemize}

 A sequence $\ell$ is said to be of
subpolynomial growth if  for every $\delta>0$ we have $\ell(n)=o(n^\delta)$, as $n\to\infty$. 
We consider the following tail regularity assumptions  for $(\rho,\mu_{-\psi})$.
\begin{itemize}

\item[$\T$] Let $0<\beta\leq 1$.  There exist $c_{\return}>0$ and {$\error\in (0,1]$ } and a sequence $\ell$ of subpolynomial growth  such that, as $n \to \infty$, 
\[
\mu_{-\psi}(\{\rho> n\})=c_{\rho}\,n^{-\mingrowth}+O\!\left(n^{-\mingrowth-\error}\ell(n)\right).
\]

\item[$(\mathrm{T}_{\beta})$] Let $0<\beta\leq 1$. There exists
$c_{\return}>0$ such that, as $n\to\infty$,
\[
\mu_{-\psi}(\{\rho>n\})
\sim
c_{\return}n^{-\beta}.
\]
\end{itemize}

The case $\beta=1$ was handled in \cite{AJ26}.
To state our result, if $0<\beta<1$ and $\vartheta>1-\beta$, we define
\[
\secondorder
:=\lim_{N\to\infty}
\left(
\frac{1}{c_\rho}\sum_{n=0}^{N-1}\mu_{-\psi}(\{\rho>n\})
-\frac{N^{1-\beta}}{1-\beta}
\right).
\]

Let $\zeta$ be the Riemann zeta function.

\begin{thm}
\label{thm:cms-1}
Let $(E_{A},\sigma)$ be a finitely primitive countable
Markov shift, and let $\rho$ be an inducing time with bounded multiplicity.
Let $\psi:E_{A}\to\mathbb{R}$ be H\"older continuous on cylinders satisfying
(N) and (UE). Assume furthermore that there exists $0<\mingrowth<1$
such that $(\return,\psi)$ satisfies $\CG$. Then we have the following:
\begin{enumerate}

\item We have, as $s\searrow0$,
\[
P(-\psi-s\return)\asymp-s^{\mingrowth}, \quad
-\frac{\partial}{\partial s}P(-\psi-s\return)\asymp s^{\mingrowth-1}.
\]

\item If $(\return,\mu_{-\psi})$ satisfies
$(\mathrm{T}_{\mingrowth})$, then, as $s\searrow0$,
\[
P(-\psi-s\return)
\sim
-c_{\return}\Gamma(1-\mingrowth)s^{\mingrowth}.
\]
Moreover, as $s\searrow0$,
\[
\frac{\partial}{\partial s}P(-\psi-s\return)
\sim
-c_{\return}\mingrowth\Gamma(1-\mingrowth)
s^{\mingrowth-1}.
\]

\item If $(\return,\mu_{-\psi})$ satisfies $\T$ and
$\error>1-\mingrowth$, then for every
$0<\epsilon<\mingrowth+\error-1$, we have, as $s\searrow0$,
\[
P(-\psi-s\return)
=
-c_{\return}\left(
\Gamma(1-\mingrowth)s^{\mingrowth}
+\secondorder s
\right)
+O(s^{1+\epsilon})
+O(s^{2\mingrowth}).
\]
Moreover, as $s\searrow0$,
\[
\frac{\partial}{\partial s}P(-\psi-s\return)
=
-c_{\return}\left(
\mingrowth\Gamma(1-\mingrowth)s^{\mingrowth-1}
+\secondorder
\right)
+O(s^{\epsilon})
+O(s^{2\mingrowth-1}).
\]

\item If $(\return,\mu_{-\psi})$ satisfies $\T$ and
$\error\leq1-\mingrowth$, then for every
$0<\epsilon<\error$, we have, as $s\searrow0$,
\[
P(-\psi-s\return)
=
-c_{\return}\Gamma(1-\mingrowth)s^{\mingrowth}
+O(s^{\mingrowth+\epsilon})
+O(s^{2\mingrowth}).
\]
Moreover, as $s\searrow0$,
\[
\frac{\partial}{\partial s}P(-\psi-s\return)
=
-c_{\return}\mingrowth\Gamma(1-\mingrowth)s^{\mingrowth-1}
+O(s^{\mingrowth+\epsilon-1})
+O(s^{2\mingrowth-1}).
\]

\end{enumerate}
\end{thm}

Our second main theorem studies the function $s:\mathbb{R}\to \mathbb{R}$ given by  
\begin{equation}\label{s-variational}
s(t)
:=
\sup\left\{
\frac{h(\mu)-t\int\psi\,d\mu}{\int\rho\,d\mu}
:
\mu\in M(\shift),\;
\int\rho\,d\mu<\infty \right\}.
\end{equation}
We call $s$ the induced pressure associated with $(\rho,\psi)$ (see \cite{MR3190211, MR3390889}).  Note that $s$ is well defined because $\int \rho d\mu<\infty$ implies $\int \psi d\mu<\infty$ by $\CG$. Clearly, $s$ is convex and finite, hence continuous.  Moreover, by (UE), $s$ is non-increasing. By considering measures supported on periodic orbits and using $\CG$, it follows that  $s$ is non-negative.  On the other hand, by  (N) and the variational principle for pressure, it follows that $s(1)=0$ and therefore, $s(t)=0$ for all $t\ge 1$. 
{Moreover, for all $t\leq 1$ we have}
\begin{align}\label{eq def s(t)}
    P(-t\psi-s(t)\rho)=0.
\end{align}
By the analyticity of pressure and the implicit function theorem (see Theorem \ref{thm regularity of pressure}),  $s$ is analytic on $(-\infty,1)$. Note that by (UE) and $\CG$ we have  $0<\int \psi d\mu_{-\psi}<+\infty$.

\begin{thm}\label{s-asymp}
Let $(E_{A},\sigma)$ be a finitely primitive countable
Markov shift, and let $\rho$ be an inducing time with bounded
multiplicity. Let $\psi:E_{A}\to\mathbb{R}$ be H\"older continuous on cylinders satisfying (N) and (UE). Assume furthermore that there exists $0<\mingrowth<1$ such that $(\return,\psi)$
satisfies $\CG$.  
Then we have the following:
\begin{enumerate}

\item We have as $t\nearrow1$
\[
s(t)\asymp(1-t)^{1/\mingrowth} \text{ and }
s'(t)\asymp-(1-t)^{\frac{1-\mingrowth}{\mingrowth}}.
\]

\item If $(\return,\mu_{-\psi})$ satisfies $(\mathrm{T}_{\beta})$,  then we have as $t\nearrow1$
\[
s(t)\sim \left(\frac{\int\psi d\mu_{-\psi}}{c_{\return}\Gamma(1-\mingrowth)}\right)^{1/\mingrowth}(1-t)^{1/\mingrowth} \text{ and } s'(t)\sim -\left(\frac{\int \psi d\mu_{-\psi}}{\beta^{\beta}c_\return\Gamma(1-\beta)}\right)^{1/\beta}(1-t)^{\frac{1-\beta}{\beta}}.
\]

\item If $(\return,\mu_{-\psi})$ satisfies $\T$ and $\error>1-\mingrowth$, then for every $0<\epsilon<(\mingrowth+\error-1)/\mingrowth$ we have, as $t\nearrow1$,
\begin{align*}
s(t)=&
\left(\frac{\int\psi d\mu_{-\psi}}{c_{\return}\Gamma(1-\mingrowth)}\right)^{1/\mingrowth}(1-t)^{1/\mingrowth}
\\&
\Bigg(
1-
\frac{\secondorder}{\Gamma(1-\mingrowth)}
\left(\frac{\int\psi d\mu_{-\psi}}{c_{\return}\Gamma(1-\mingrowth)}\right)^{1/\mingrowth-1}(1-t)^{1/\mingrowth-1}
\\&
+O\left((1-t)^{2/\mingrowth-2}\right)
+O_{\epsilon}\left((1-t)^{1/\mingrowth-1+\epsilon}\right)
+O\left((1-t)\log(1-t)\right)
\Bigg)^{1/\mingrowth}
\end{align*}
and
\begin{align*}
s'(t)=&
\bigg(-\int\psi d\mu_{-\psi}
+O((1-t)(-\log(1-t)))\bigg)
\\&
\times
\bigg(
c_{\return}\big(
\mingrowth\Gamma(1-\mingrowth)s(t)^{\mingrowth-1}
+\secondorder
\big)
\\&
\qquad
+O_{\epsilon}((1-t)^{\epsilon})
+O((1-t)^{2-1/\mingrowth}(-\log(1-t)))
\bigg)^{-1}.
\end{align*}

\item If $(\return,\mu_{-\psi})$ satisfies $\T$ and $\error\leq1-\mingrowth$, then for every $0<\epsilon<\error/\mingrowth$ we have, as $t\nearrow1$,
\[
s(t)=
\left(\frac{\int\psi d\mu_{-\psi}}{c_{\return}\Gamma(1-\mingrowth)}\right)^{1/\mingrowth}
(1-t)^{1/\mingrowth}
\left(
1+
O_{\epsilon}\left((1-t)^{\epsilon}\right)
+
O\left((1-t)\log(1-t)\right)
\right)
\]
and
\[
s'(t)=
\frac{
-\int\psi d\mu_{-\psi}
+O((1-t)(-\log(1-t)))
}{
c_{\return}\mingrowth\Gamma(1-\mingrowth)s(t)^{\mingrowth-1}
+
O_{\epsilon}\left((1-t)^{\epsilon-(1/\mingrowth-1)}\right)
+
O((1-t)^{2-1/\mingrowth}\log(1-t))
}.
\]

\end{enumerate}
\end{thm}

Note that Theorem~\ref{s-asymp} implies that $s$ is continuously differentiable at
$t=1$ with $s'(1)=0$. Moreover, $s$ satisfies $s''>0$ on $(-\infty,1)$. Indeed, by
standard arguments involving the asymptotic variance (see
\cite[Section~13.9.2]{Urbanskinoninvertible}), the convex and real-analytic function $s$ satisfies
either $s''>0$ on $(-\infty,1)$ or it is affine. The latter case is impossible by
Theorem~\ref{s-asymp}.

As in \cite{AJ26}, we define the variational rate
function $\I\colon[0,\infty)\to\mathbb R\cup\{+\infty\}$ associated
with $(\rho,\psi)$ by
\begin{equation}
 \I(a):=-\sup\left\{
 \frac{h(\mu)-\int\psi\,d\mu}{\int\rho\,d\mu}:
 \mu\in M(\sigma),\ \int\rho\,d\mu<\infty,\
 \frac{\int\psi\,d\mu}{\int\rho\,d\mu}=a
 \right\}.
 \label{eq def rate function}
\end{equation}
We also define the variational spectrum
$\Ly\colon[0,\infty)\to\mathbb R\cup\{-\infty\}$ associated with
$(\rho,\psi)$ by
\begin{equation}
 \Ly(a):=\sup\left\{
 \frac{h(\mu)}{\int\psi\,d\mu}:
 \mu\in M(\sigma),\ \int\rho\,d\mu<\infty,\
 \frac{\int\psi\,d\mu}{\int\rho\,d\mu}=a
 \right\}.
 \label{eq def Lyapunov spectrum}
\end{equation}
Note that for $a>0$ we have
\[
 1-\Ly(a)=\frac{\I(a)}{a}.
\]
As a consequence of Theorem~\ref{s-asymp} we obtain the following corollary.
\begin{cor}\label{cor:IL}
Under the assumptions of Theorem~\ref{s-asymp}, we have the following.
\begin{enumerate}
\item As $a\searrow0$,
\[
 \I(a)\asymp a^{\frac1{1-\beta}}
 \quad\text{and}\quad
 1-\Ly(a)\asymp a^{\frac{\beta}{1-\beta}}.
\]
\item If in addition $(\rho,\mu_{-\psi})$ satisfies $(\mathrm{T}_\beta)$, then, as $a\searrow0$,
\[
 \I(a)=a(1-\Ly(a))\sim (1-\beta)
 \left(\frac{\beta^\beta c_\rho\Gamma(1-\beta)}{\int\psi\,d\mu_{-\psi}}\right)^{\frac1{1-\beta}}
 a^{\frac1{1-\beta}}.
\]
\item If in addition $(\rho,\mu_{-\psi})$ satisfies $\T$
with $\beta>1/2$ and $\vartheta>1-\beta$, then, as $a\searrow0$,
\[
\begin{aligned}
 \I(a)=a(1-\Ly(a))={}&(1-\beta)
 \left(\frac{\beta^\beta c_\rho\Gamma(1-\beta)}{\int\psi\,d\mu_{-\psi}}\right)^{\frac1{1-\beta}}
 a^{\frac1{1-\beta}}\\
 &\times \left(1+
 \frac{\beta c_\rho \secondorder}{(1-\beta)\int\psi\,d\mu_{-\psi}}\,a+o(a)\right).
\end{aligned}
\]
\end{enumerate}
\end{cor}
By Corollary~\ref{cor:IL}(1), we have
$\lim_{a\searrow0}\I(a)=0$ and $\lim_{a\searrow0}\Ly(a)=1$.
On the other hand, by (UE) we have $\I(0)=+\infty$ and
$\Ly(0)=-\infty$.

\begin{rem1} 
For Fuchsian Schottky groups with parabolic elements, whose limit set
has Hausdorff dimension $\delta\in(1/2,1)$, polynomial asymptotics of
the cusp winding spectrum were first obtained in \cite{AJSchottky}. This
corresponds to $\beta=2\delta-1$. There, the level sets are given by
the Birkhoff averages of $\rho$, that is, by $\int\rho\,d\mu=\alpha$ with
$\alpha\to\infty$, and the first order constant is expressed in geometric terms.
\end{rem1}

We prove Theorems \ref{thm:cms-1} and \ref{s-asymp}  by extending the methods developed in
\cite{AJ26} for the case corresponding to $\beta=1$. In what follows, we outline the proof.
Let $\psi$ be a potential and let $\rho$ be an inducing time satisfying the assumptions of Theorem~\ref{thm:cms-1}. To prove Theorem~\ref{thm:cms-1}, we introduce in Section~\ref{subsec:polylog} the dynamical polylogarithm $D$ associated with $(\return,\mu_{-\psi})$,   which encodes  the distribution of $\rho$ with respect to the equilibrium state $\mu_{-\psi}$.
Using the conformality of $\mu_{-\psi}$, as expressed in \eqref{conformal}, we establish  a close relationship between $D(s)$ and the pressure  $P(-\psi-s\rho)$. In particular, the singular behaviour of $P(-\psi-s\rho)$ near $s=0$ is encoded  in the singular behaviour of $D(s)$ near $s=0$. By means of the Mellin transform, the dynamical  polylogarithm $D$  can be expressed in terms of the Gamma function and  a Dirichlet series $L$ for $(\return,\mu_{-\psi})$, introduced in Section~\ref{subsec:polylog}. 
Furthermore, by adapting the argument in the proof of
\cite[Proposition 4.1]{AJ26}, one can show that
condition $\T$ is equivalent to condition $\W$
and that condition $(T_\beta)$ is equivalent to
condition $(W_\beta)$ (see Proposition \ref{lem:tail} and Appendix \ref{appendix}).
This enables us to derive the asymptotic behavior of $D(s)$ near $s=0$ under various tail conditions. Using these asymptotic estimates, we prove Theorem
\ref{thm:cms-1}. Theorem \ref{s-asymp} then follows
essentially from Theorem \ref{thm:cms-1}.

The outline of this paper is as follows. 
In Section \ref{sec application}, we apply the results of Section \ref{sec1} to intermittent maps  with Gibbs-Markov inducing structure.  
In Section~\ref{sec thermodynamic formalism}, we describe the basic properties of the thermodynamic formalism for countable Markov shifts. 
In Section \ref{subsec:polylog}, we introduce  the dynamical polylogarithm.
In Section \ref{sec Proof of CMS theorems}, we prove our main results.

\subsection*{Notations.} We use the standard Landau notation $O(\cdot)$ and  $o(\cdot)$ for sequences and functions. We write $f\sim g$ if $f/g\to 1$ in the relevant limit. We also  write $f\ll g$ if $f=O(g)$, and  $f\asymp g$ if $f\ll g$ and $g \ll f$.  Subscripts indicate  the dependence of the implied constants.

\section{Applications to intermittent maps with Gibbs-Markov inducing structure}\label{sec application}

Let $X$ be a topological space, let $T:X\to X$ be a Borel measurable
map, and let $\psi:X\to\mathbb{R}$ be a bounded Borel measurable function.
Define for $t\in\mathbb{R}$ the pressure 
\[
P(-t\psi):=\sup\left\{ h(\mu)-t\int\psi\,d\mu:\mu\in M(T)\right\} .
\]
For $a>0$ we also define the variational spectrum associated with $\psi$ by
\[
 \Ly(a):=\frac1a\sup\left\{h(\mu):\mu\in M(T),\
                          \int\psi\,d\mu=a\right\},
\]
and the rate function associated with $\psi$ by
\[
 \I(a):=-\sup\left\{h(\mu)-\int\psi\,d\mu:\mu\in M(T),\
                           \int\psi\,d\mu=a\right\}.
\]

We assume that $T$ admits a $\sigma$-finite, conservative, ergodic,
$T$-invariant Borel measure $m$ on $X$. We say that  $(X,T,m,\psi)$ has a
Gibbs-Markov inducing structure $(Y,\rho,\CMS,\sigma,\Pi)$ if the following
conditions hold.
\begin{itemize}
\item[(GMI1)] The set $Y\subset X$ satisfies $m(Y)=1$ and $\rho:Y\to\mathbb{N}$
is the first return time to $Y$. 
\item[(GMI2)] $(\CMS,\sigma)$ is a finitely primitive countable Markov shift with
continuous coding map $\Pi:\CMS\to Y$ satisfying $\indu\circ\Pi=\Pi\circ\sigma$,
where the induced map $\indu:Y\rightarrow Y$ is defined by 
\begin{equation}
\indu(y):=T^{\rho(y)}(y),\quad y\in Y.\label{induced return}
\end{equation}
Furthermore,  $\rho\circ \Pi$ depends only on 1-cylinders and has bounded multiplicity.  
\item[(GMI3)] The coding map $\Pi$ is almost surely injective with respect to each
Gibbs measure on $\CMS$. 
\item[(GMI4)] For the induced potential $\indupote:Y\to\mathbb{R}$, defined by
\begin{equation}
\indupote(x):=\sum^{\rho(x)-1}_{k=0}\psi(T^{k}x),\label{inducedgeometric}
\end{equation}
the potential $\indupote\circ\Pi$ is H\"older continuous on cylinders
and satisfies (N). 
\item[(GMI5)] For the measure $m$ we have
\begin{equation}
m|_{Y}=
\mu_{-\indupote\circ\Pi}\circ \Pi^{-1},
\label{compatible}
\end{equation}
where $\mu_{-\indupote\circ\Pi}$ denotes the unique equilibrium state
for  $-\indupote\circ\Pi$. Assume furthermore that $\int|\psi|dm<\infty$.
\end{itemize}
We also consider the following properties of the inducing structure:
\begin{itemize}
\item[(S)]  The saturation property holds if for each $t<1$ sufficiently close to $1$ we have
\begin{align}
P(-t\psi)=s(t),\label{eq Pressure and s}
\end{align}
where $s$ denotes the induced pressure associated with $(\rho\circ\Pi,\indupote\circ\Pi)$.
\item[{(UE)}] There exists $N\in\mathbb{N}$ such that ${\inf_{\Pi(\CMS)}}\sum^{N-1}_{k=0}\indupote\circ(\indu)^{k}>0$. 
\item[(CG$_\beta$)]  Let $0<\beta\leq 1$. There exists a function
$\xi:E_A\to(0,\infty)$ such that
\[
\#\xi(E_A)<\infty,
\]
$\xi|_{[\tau]}$ is constant for every $\tau\in E$,
\[
\tilde \phi\circ \Pi=(1+\xi)\log\rho\circ \Pi+O(1),
\]
and, for all sufficiently large $n$,
\[
\min\{\xi(\tau):\rho\circ \Pi(\tau)=n\}=\beta.
\]

\item[$\T$] Let $0<\beta\leq 1$.  There exist $c_{\return}>0$ and {$\error\in (0,1]$ } and a sequence $\ell$ of subpolynomial growth  such that, as $n \to \infty$, 
\[
m(\{\rho> n\})=c_{\rho}\,n^{-\mingrowth}+O\!\left(n^{-\mingrowth-\error}\ell(n)\right).
\]

\item[$(\mathrm{T}_{\beta})$] Let $0<\beta\leq 1$. There exists
$c_{\return}>0$ such that, as $n\to\infty$,
\[
m(\{\rho>n\})
\sim
c_{\return}n^{-\beta}.
\]

\end{itemize}
By (CG) and Kac's formula, we have  that $\int \psi dm<\infty$.  Moreover, by (UE) we have $\int \psi dm>0$. 
Let $P(t):=P(-t\psi)$.
If $\T$ holds and $0<\beta<1$ and $\vartheta>1-\beta$, we define
\[
\secondorder
:=\lim_{N\to\infty}
\left(
\frac{1}{c_\rho}\sum_{n=0}^{N-1}m(\{\rho>n\})
-\frac{N^{1-\beta}}{1-\beta}
\right).
\]
The proof of the following theorem is given in Section~\ref{sec proof of thm application}.

\begin{thm}\label{thm application}
Assume that there exists $0<\mingrowth<1$ such that $(X,T,m,\psi)$ admits a Gibbs-Markov
inducing structure $(Y,\rho,\CMS,\sigma,\Pi)$ satisfying (S), (UE) and (CG$_\beta$). 
Then we have the following:
\begin{enumerate}

\item We have as $t\nearrow1$
\[
P(t)\asymp(1-t)^{1/\mingrowth} \text{ and }
P'(t)\asymp-(1-t)^{\frac{1-\mingrowth}{\mingrowth}}.
\]
Moreover, we have, as $a\searrow0$,
\[
 \I(a)\asymp a^{\frac1{1-\beta}}
 \quad\text{and}\quad
 1-\Ly(a)\asymp a^{\frac{\beta}{1-\beta}}.
\]

\item If $(Y,\rho,\CMS,\sigma,\Pi)$ satisfies $(\mathrm{T}_{\beta})$,  then we have as $t\nearrow1$
\[
P(t)\sim \left(\frac{\int\psi dm}{c_{\return}\Gamma(1-\mingrowth)}\right)^{1/\mingrowth}(1-t)^{1/\mingrowth} \text{ and } P'(t)\sim -\left(\frac{\int \psi dm}{\beta^{\beta}c_\return\Gamma(1-\beta)}\right)^{1/\beta}(1-t)^{\frac{1-\beta}{\beta}}.
\]
Moreover, we have, as $a\searrow0$,
\[
 \I(a)=a(1-\Ly(a))\sim (1-\beta)
 \left(\frac{\beta^\beta c_\rho\Gamma(1-\beta)}{\int\psi\,dm}\right)^{\frac1{1-\beta}}
 a^{\frac1{1-\beta}}.
\]

\item If $(Y,\rho,\CMS,\sigma,\Pi)$ satisfies $\T$ and $\error>1-\mingrowth$, then for every $0<\epsilon<(\mingrowth+\error-1)/\mingrowth$ we have, as $t\nearrow1$,
\begin{align*}
P(t)=&
\left(\frac{\int\psi dm}{c_{\return}\Gamma(1-\mingrowth)}\right)^{1/\mingrowth}(1-t)^{1/\mingrowth}
\\&
\Bigg(
1-
\frac{\secondorder}{\Gamma(1-\mingrowth)}
\left(\frac{\int\psi dm}{c_{\return}\Gamma(1-\mingrowth)}\right)^{1/\mingrowth-1}(1-t)^{1/\mingrowth-1}
\\&
+O\left((1-t)^{2/\mingrowth-2}\right)
+O_{\epsilon}\left((1-t)^{1/\mingrowth-1+\epsilon}\right)
+O\left((1-t)\log(1-t)\right)
\Bigg)^{1/\mingrowth}
\end{align*}
and
\begin{align*}
P'(t)=&
\bigg(-\int\psi dm
+O((1-t)(-\log(1-t)))\bigg)
\\&
\times
\bigg(
c_{\return}\big(
\mingrowth\Gamma(1-\mingrowth)P(t)^{\mingrowth-1}
+\secondorder
\big)
\\&
\qquad
+O_{\epsilon}((1-t)^{\epsilon})
+O((1-t)^{2-1/\mingrowth}(-\log(1-t)))
\bigg)^{-1}.
\end{align*}
Moreover, if $\beta>1/2$, then, as $a\searrow0$,
\[
\begin{aligned}
 \I(a)=a(1-\Ly(a))={}&(1-\beta)
 \left(\frac{\beta^\beta c_\rho\Gamma(1-\beta)}{\int\psi\,dm}\right)^{\frac1{1-\beta}}
 a^{\frac1{1-\beta}}\\
 &\times \left(1+
 \frac{\beta c_\rho \secondorder}{(1-\beta)\int\psi\,dm}\,a+o(a)\right).
\end{aligned}
\]

\item If $(Y,\rho,\CMS,\sigma,\Pi)$ satisfies $\T$ and $\error\leq1-\mingrowth$, then for every $0<\epsilon<\error/\mingrowth$ we have, as $t\nearrow1$,
\[
P(t)=
\left(\frac{\int\psi dm}{c_{\return}\Gamma(1-\mingrowth)}\right)^{1/\mingrowth}
(1-t)^{1/\mingrowth}
\left(
1+
O_{\epsilon}\left((1-t)^{\epsilon}\right)
+
O\left((1-t)\log(1-t)\right)
\right)
\]
and
\[
P'(t)=
\frac{
-\int\psi dm
+O((1-t)(-\log(1-t)))
}{
c_{\return}\mingrowth\Gamma(1-\mingrowth)P(t)^{\mingrowth-1}
+
O_{\epsilon}\left((1-t)^{\epsilon-(1/\mingrowth-1)}\right)
+
O((1-t)^{2-1/\mingrowth}\log(1-t))
}.
\]

\end{enumerate}

\end{thm}

\section{Thermodynamic formalism on countable Markov shifts}\label{sec thermodynamic formalism}
In this section, we recall results from the thermodynamic formalism for countable Markov shifts. For details, we refer the reader to \cite[Section 2]{mauldin2003graph}  and \cite[Sections 17, 18 and 20]{Urbanskinoninvertible}.
  Let $\edge\subset \mathbb{N}$ and let $A:\edge\times \edge\rightarrow \{0,1\}$ be an incidence matrix. 
The countable Markov shift $(\CMS,\shift)$ is then given by  
\[
\CMS:=\{\tau\in \edge^{\mathbb{N}\cup\{0\}}:A_{\tau_{n-1},\tau_{n}}=1,n\in\mathbb{N}\}
\]
and the left shift $\shift:\CMS\rightarrow\CMS$.
We denote by $\CMS^n$ the set of all admissible
words of length $n\in\mathbb{N}$ with respect to $A$. For convenience, we set $\CMS^0:=\{\emptyset\}$, where $\emptyset$ denotes the empty word.
We denote
by $\CMS^{*}$ the set of all admissible words which have a finite length
(i.e. $\CMS^*=\cup_{n=0}^\infty\CMS^{n}$).
For $n,l\in\mathbb{N}$, $\tau\in \edge_A^{n}$ and $\tau'\in \edge_A^{l}$ we define $\tau\tau':=\tau_0\cdots\tau_{n-1}\tau'_{0}\cdots\tau'_{l-1}\in \edge^{n+l}$.
For $\tau\in \CMS^{n}$ ($n\in\mathbb{N}$) we define the cylinder set of $\tau$ by
\[[\tau]:=\{\tau'\in\CMS:\tau'_{i}=\tau_{i},0\leq i\leq n-1\}.\]
We endow $\CMS$
with the shift metric $d$ which is for $\tau,\tau'\in \CMS$ defined by 
\[
d(\tau,\tau')=\exp(-\inf\{k\ge 0:\,\, \tau_k \neq \tau_k' \}).
\]
$\CMS$ is said to be finitely primitive if there exist {$\ell \in \mathbb{N}$}  and a finite set {$F \subset \CMS^{\ell}$}  such that for all $\tau,\tau'\in \edge$ there exists $a=a(\tau,\tau')\in F$ for which $\tau a\tau'\in \CMS^*$. In the following, we always assume that $\CMS$ is finitely primitive unless otherwise stated.

A function $\phi:\CMS \rightarrow \mathbb{R}$ is said to be H\"older continuous on cylinders with exponent $\Holderexponent>0$ if 
\begin{align}\label{eq def weakly holder}
v_\Holderexponent(\phi):=
\sup_{n\geq 1}
\sup_{\tau\in \CMS^n}
\sup
\left\{\frac{|\phi(\tau')-\phi(\tilde \tau')|}{(d(\tau',\tilde\tau'))^\Holderexponent}
:\tau',\tilde\tau'\in[\tau],\ \tau'\neq\tilde\tau'\right\}<\infty.
\end{align}
A function $\phi:\CMS \rightarrow \mathbb{R}$ is said to be H\"older continuous on cylinders if there exists $\Holderexponent>0$ such that $\phi$ is H\"older continuous on cylinders with exponent $\Holderexponent$.

 For a continuous function $\phi$ on $\CMS$ the topological pressure of $\phi$ introduced by Mauldin and Urba\'nski \cite{mauldin2003graph} is given as
\begin{align}\label{eq def pressure}
P(\phi):=\lim_{n\to\infty}
\frac{1}{n}
\log
\sum_{\tau\in \CMS^n}
\exp
\left(\sup_{\tau'\in[\tau]}
S_n \phi (\tau')
\right),
\end{align}
where $S_n \phi = \sum_{k=0}^{n-1} \phi\circ\shift^k$ denotes the ergodic sum.

Let $\return$ be an inducing time having bounded multiplicity and let $\psi:\CMS\to\mathbb{R}$ be H\"older continuous on cylinders satisfying (N) and (UE). Assume furthermore that there exists $0<\mingrowth<1$ such that $(\rho,\psi)$
satisfies $\CG$.
In the following, we fix an exponent $\Holderexponent$ such that $\psi$ is H\"older continuous on cylinders with exponent $\Holderexponent$. Note that the potential $\return$ is H\"older continuous on cylinders with exponent $\Holderexponent$.
We define the function $p:\mathbb{R}^2\rightarrow \mathbb{R}{\cup \{\infty \}}$ by
       \[
       p(t,s):=P(-t\psi-s\return).
       \]
Let 
\[
\Fin:=\{(t,s)\in\mathbb{R}^2:p(t,s)<\infty\}.
\]
By \cite[Proposition 2.1.9]{mauldin2003graph}, we have that  $(t,s)\in \Fin$
  if and only if 
 \[
 \sum_{e\in \edge}\exp\left(\sup_{\tau\in[e]}(-t\psi-s\return)(\tau)\right)<\infty.
 \]
Since $\rho$ has bounded multiplicity, it follows from $\CG$ that  
 \begin{align}\label{eq finiteness pressure}
 \Fin=\mathbb{R}\times(0,\infty)\cup((1+\mingrowth)^{-1},\infty)\times\{0\} .
  \end{align}

We denote by $M(\shift)$ the set of $\shift$-invariant Borel probability measures on $\CMS$.
For $(t,s)\in \Fin$ we call $\mu\in M(\shift)$  an equilibrium state for $-t\psi -s\return$ if 
\[p(t,s)=h(\mu)+\int (-t \psi -s\return) d\mu\quad  \text{ and }\int (-t \psi -s\return) d\mu>-\infty.
\]
For $(t,s)\in \Fin$ a Borel probability measure on $\CMS$ is called a Gibbs measure for $-t \psi -s\return$ if there exists a constant $Q\geq 1$ such that for every $n\in\mathbb{N}$, $\tau\in \CMS^n$ and $\tau'\in[\tau]$ we have
\begin{align}\label{eq gibbs}
\frac{1}{Q}\leq \frac{\mu([\tau])}{\exp (S_n(-t\psi-s\rho)(\tau')-p(t,s)n)}\leq Q. 
\end{align}

 We denote by $C_b(\CMS)$ the set of bounded  continuous functions on $\CMS$ equipped with the supremum norm $\|\cdot\|_\infty$. 
 Let $H(\CMS):=\{\phi\in C_b(\CMS):v_\Holderexponent(\phi)<+\infty \}$.
 We endow $H(\CMS)$ with the H\"older norm $\|\cdot\|_\Holderexponent$ defined by 
    $\|\phi\|_\Holderexponent:=\|\phi\|_\infty+v_\Holderexponent(\phi)$ ($\phi\in H(\CMS)$).
Note that $C_b(\CMS)$ and $H(\CMS)$ are Banach spaces.
 For all $(t,s)\in \Fin$ the Perron-Frobenius operator $\mathcal{L}_{t,s}:C_b(\CMS)\rightarrow C_b(\CMS)$ is defined by 
 \begin{align}\label{eq definition of the transfer operator}
   \mathcal{L}_{t,s}(\phi)(\tau'):=\sum_{\tau\in \shift^{-1}(\tau')}
   \exp(-t\psi(\tau)-s\return(\tau) )\phi(\tau).
\end{align}
Note that $\mathcal{L}_{t,s}$ is well-defined and bounded (\cite[Lemma 17.6.1]{Urbanskinoninvertible}). 
By \cite[Lemma 18.1.4]{Urbanskinoninvertible}, we also have $\mathcal{L}_{t,s}(H(\CMS))\subset H(\CMS)$ for all $(t,s)\in \Fin$. For $(t,s)\in \Fin$ we denote by $\mathcal{L}_{t,s}^*$ the dual operator of $\mathcal{L}_{t,s}$ acting on  the dual space $C_b^*(\CMS)$ of $C_b(\CMS)$. 
Recall that $\CMS$ is finitely primitive. Hence, we have the following fundamental facts.
\begin{thm}[{\cite[Corollary 17.7.5]{Urbanskinoninvertible}}] \label{thm:conformal}
Let $(t,s)\in  \Fin$. There exists a unique Borel probability eigenmeasure $ m_{t,s}$ of the dual operator $\mathcal{L}^*_{t,s}$ and its eigenvalue is $e^{p(t,s)}$. 
 \end{thm}
Let $(t,s)\in \Fin$. Since  $ m_{t,s}$ is an eigenmeasure of $\mathcal{L}_{t,s}^*$, for $e\in E$ and $\tau\in E$ with $A_{e,\tau}=1$ 
we have
\begin{equation}\label{conformal}
     m_{t,s}([e \tau ])
    =\exp(-p(t,s))
        \int_{[\tau]}
    \exp
    \left(-t \psi(e a)-s\return(e a)\right)
    d m_{t,s}(a).
\end{equation}

\begin{thm}[{\cite[Theorem 18.1.7 and Corollary 18.1.8]{Urbanskinoninvertible}}]\label{theorem spectrum properties}
 Let $(t,s)\in \Fin$. 
Then   $e^{p(t,s)}$ is   a simple isolated   eigenvalue of $\mathcal{L}_{t,s}:H(\CMS)\rightarrow H(\CMS)$, and the rest of the spectrum is contained in a disk around $0$ of radius strictly smaller than $e^{p(t,s)}$.
  Moreover, there exists  a unique  real-valued function $ \Phi_{t,s}\in H(\CMS)$ 
  such that $\mathcal{L}_{t,s}( \Phi_{t,s})=e^{p(t,s)}\Phi_{t,s}$ 
  and $\int \Phi_{t,s} d m_{t,s}=1$.  Moreover,  $\Phi_{t,s}$ is bounded away from zero and infinity,  
 and $\Phi_{t,s} m_{t,s}$ is the unique $\shift$-invariant Gibbs measure for $-t \psi-s\return$. 
\end{thm}
For $(t,s)\in  \Fin$ we define 
  \[ \mu_{t,s}:=\Phi_{t,s} m_{t,s},\]
  where ${m}_{t,s}$ and ${\Phi}_{t,s}$ are given by Theorems \ref{thm:conformal} and \ref{theorem spectrum properties}. Note that by $\CG$ and \eqref{eq gibbs}, for all $(t,s)\in \Fin$ we have 
  \begin{align}\label{eq equilibrium state integrability}
      \int (-t\psi-s\return)d {\mu}_{t,s}>-\infty.
  \end{align}
  Thus, $ {\mu}_{t,s}$ is the unique equilibrium state for the potential $-t\psi-s\return$.

We denote by Int$(A)$ the Euclidean interior of $A\subset \mathbb{R}^2$.
\begin{thm}[
{\cite[Theorem 20.1.12]{Urbanskinoninvertible}}]
\label{thm regularity of pressure}
The function $p$ is real-analytic
on $\text{Int}(\Fin)$. Moreover, for each $(t,s)\in\text{Int}(\Fin)$,
we have  
\begin{align}\label{eq Ruelle}
\frac{\partial}{\partial t}p(t,s)=-\int\psi d{\mu}_{t,s}\text{ and }\frac{\partial}{\partial s}p(t,s)=-\int \return d{\mu}_{t,s}.
\end{align}
\end{thm}

 Theorem \ref{thm regularity of pressure}, the inverse function theorem and \eqref{eq def s(t)} imply that the function $s$ is real analytic on $(-\infty,1)$ and
\begin{align}\label{eq derivative s}
    s'(t)=-\frac{\int \psi d\mu_{t,s(t)}}{\int \return d\mu_{t,s(t)}}. 
\end{align}

The following proposition follows from \cite[Theorems 17.6.4, 18.1.7]{Urbanskinoninvertible}. 
\begin{prop}\label{rem costant}
    Let $K\subset \Fin$ be a compact set. Then there exists a constant $D\geq 1$ such that for all 
    $(t,s)\in K$, 
    $n\in\mathbb{N}$, $\tau\in E_{A}^n$ and $\tau'\in [\tau]$ we have  
\begin{align}\label{eq gibbsuniform}
\frac{1}{D} \leq
\frac{\mu_{t,s}([\tau])}{\exp (S_n(-t\psi-s\rho)(\tau') -p(t,s)n)}\leq D 
\end{align}
and  
\begin{align}\label{eq uniform density bound}
 D^{-1}\leq\Phi_{t,s} \leq D.
\end{align}
\end{prop}

We endow the space of bounded linear operators on $H(\CMS)$ with the operator norm.
We also endow  the dual space of $H(\CMS)$ with the dual norm and denote by $\|\cdot\|^*_\Holderexponent$.
The estimates underlying the following proposition are established in the proof of \cite[Lemma 18]{CasarattoVallee} in the setting of the full shift $\mathbb{N}^\mathbb{N}$. Their argument uses the spectral gap property of the Perron--Frobenius operator, which continues to hold in our finitely primitive setting  (see Theorem \ref{theorem spectrum properties}).   
Adapting this argument and utilizing arguments from \cite{SarigCMP}, we can show the following (see \cite[Proposition 3.5]{AJ26}):

\begin{prop}\label{prop convergence speed of phi and m}
We have, as $t\nearrow1$ and $s\searrow0$, 
\[
\|  \Phi_{1,0}-  \Phi_{t,s}\|_\Holderexponent =
   O(|1-t|+|p(1,s)|) 
    \text{ and }
    \|  m_{1,0}-   m_{t,s}\|_\Holderexponent^*=O(|1-t|+|p(1,s)|).
\]
\end{prop}

Let $K\subset \Fin \cap((0,\infty)\times \mathbb{R})$  be a compact set. 
Since $\rho$ has bounded multiplicity, $\CG$ and  Proposition \ref{rem costant} imply that there exists a constant $C\geq 1$ such that for all $(t,s)\in K$ and $n\geq N_\return$, we have 
\begin{align}\label{eq uniform gibbs}
C^{-1}{n^{-(1+\mingrowth)t}e^{-sn}e^{-p(t,s)}}\leq{\mu_{t,s}(\{\rho=n\})}\leq C{n^{-(1+\mingrowth)t}e^{-sn}e^{-p(t,s)}}
.
\end{align}
This implies that for all $(t,s)\in K$ and $n\geq N_\return$ we have
\begin{align}\label{eq estimate return uniform}
C^{-1} 
{e^{-p(t,s)}}
\sum_{l=n}^{\infty}
\frac{e^{-sl}}{l^{(1+\mingrowth)t-1}}\leq\int_{\{\rho\ge n\}} \rho\,d\mu_{t,s}\leq C 
{e^{-p(t,s)}}
\sum_{l=n}^{\infty}
\frac{e^{-sl}}{l^{(1+\mingrowth)t-1}}.
\end{align}

The following lemma can be proved by an argument similar to
that in \cite[Lemma 3.6]{AJ26}. We therefore provide its proof in the appendix.
\begin{lemma}\label{lemma differene measure}
For every $a\in\xi(E_A)$, as $t\nearrow1$ and $s\searrow0$,
\begin{align*}
\mu_{t,s}(\{\rho=l,\xi=a\})
=
&e^{-sl}\mu_{1,0}(\{\rho=l,\xi=a\})
\\&+
O\left(
e^{-sl}l^{-(1+a)t}
\bigl(
|p(1,s)|+(1-t)(1+\log l)
\bigr)
\right).
\end{align*}
    \end{lemma}

\begin{lemma}
\label{lem:continuity_phi_integral}  We have as $t\nearrow 1$,
\[
\sup_{\substack{u\in[t,1]\\0\le r\le s(t)}}
\left|
\int \psi\,d\mu_{u,r}
-
\int \psi\,d\mu_{1,0}
\right|
=
O(|p(1,s(t))|)+O(1-t)
+
O\!\left(s(t)^{\mingrowth}|\log s(t)|\right).
\]

\end{lemma}
\begin{proof}
It suffices to show that, as $u\nearrow 1$ and $r\searrow 0$, 
\[
\left|
\int \psi\,d\mu_{u,r}
-
\int \psi\,d\mu_{1,0}
\right|
=
O(|p(1,r)|)+O(1-u)
+O(r^{\mingrowth}(\log r)).
\]
Recall that $\xi(E_A)$ is finite.
Thus, by (CG$_\beta$) and Proposition~\ref{prop convergence speed of phi and m},
it suffices to verify 
for each
$a\in\xi(E_A)$,
\[
\left|\int_{\{\xi=a\}}\log\return\,d\mu_{u,r}
-
\int_{\{\xi=a\}}\log\return\,d\mu_{1,0}
\right|
=
O(|p(1,r)|)+O(1-u)
+O(r^{\mingrowth}(\log r)).
\]
For each such $a$, we have
\begin{align*}
&
\left|
\int_{\{\xi=a\}}\log\return\,d\mu_{u,r}
-
\int_{\{\xi=a\}}\log\return\,d\mu_{1,0}
\right|
\\
&\leq
\sum_{n=1}^{\infty}(\log n)
\left|
\mu_{u,r}(\{\return=n,\xi=a\})
-
e^{-rn}\mu_{1,0}(\{\return=n,\xi=a\})
\right|
\\
&\quad+
\sum_{n=1}^{\infty}
(1-e^{-rn})(\log n)
\mu_{1,0}(\{\return=n,\xi=a\}).
\end{align*}
For the first series, by Lemma~\ref{lemma differene measure},
\begin{align*}
&
\sum_{n=1}^{\infty}(\log n)
\left|
\mu_{u,r}(\{\return=n,\xi=a\})
-
e^{-rn}\mu_{1,0}(\{\return=n,\xi=a\})
\right|
\\
&\ll
\sum_{n=1}^{\infty}
(\log n)e^{-rn}n^{-(1+a)u}
\left(
|p(1,r)|+(1-u)(1+\log n)
\right)
\\
&=
O(|p(1,r)|)+O(1-u).
\end{align*}
For the second series, note that by an elementary calculation, we have,  
as $s\searrow0$,
\[
\sum^{\infty}_{\ell=1}
\frac{(1-e^{-s\ell})\log\ell}{\ell^{1+\mingrowth}}
=O\!\left(s^{\mingrowth}|\log s|\right)
\]
Thus, by \eqref{eq uniform gibbs}, we obtain 
$\sum^{\infty}_{n=1}(1-e^{-rn})(\log n)\mu_{1,0}(\{\rho=n\})=O(r^{\mingrowth}|\log r|)$.
Since $\xi(E_A)$ is finite, summing over $a\in\xi(E_A)$ gives the
desired estimate. The proof is complete.
\end{proof}

\section{Dynamical polylogarithm}\label{subsec:polylog}
 Throughout this section, let $(E_{A},\shift)$ be a finitely primitive countable
Markov shift, and let $\rho$ be an inducing time with bounded
multiplicity. Let $\psi:E_{A}\to\mathbb{R}$ be H\"older continuous on cylinders satisfying (N) and (UE). Assume furthermore that there exists $0<\mingrowth<1$ such that $(\rho,\psi)$
satisfies $\CG$.

We also introduce  the following tail  conditions for  $(\rho,\mu_{-\psi})$.
\begin{itemize}
\item[$\W$]   There exist $c_{\rho}>0$ and $\error\in (0,1]$ and a sequence $\ell$ of subpolynomial growth such that, as $N \to \infty$, 
\[
\sum_{n=1}^N n^{1+\mingrowth} \mu_{-\psi}(\{\rho= n\})=c_{\rho}\mingrowth N+ O\!\left(N^{1-\error}\ell(N)\right) .
\]
\item[$(\text{W}_\beta)$]
There exists $c_{\rho}>0$ such that, as $N\to\infty$,
\[
\sum_{n=1}^N n^{1+\mingrowth}\mu_{-\psi}(\{\rho=n\})
\sim c_{\rho}\mingrowth N.
\]
\end{itemize}
For $N\in\mathbb{N}$ we define 
\[
A(N):=\frac{1}{c_\return\mingrowth}\sum_{n=1}^N n^{1+\mingrowth}\mu_{-\psi}(\{\return=n\}).
\]

The following proposition can be proved by an argument similar to
that in \cite[Proposition]{AJ26}. We therefore provide its proof in the appendix.
\begin{prop}\label{lem:tail}
The conditions $\T$ and $\W$ are equivalent.
Moreover, $(T_\beta)$ and $(W_\beta)$ are equivalent.
\end{prop}

We define the functions 
\[
\Li(u,s)=\sum_{l=1}^\infty \frac{e^{-s l}}{l^u}
\text{ and }
\Li_1(u,s)=\sum_{l=1}^\infty \frac{e^{-s l}}{l^{u}}\log l
,\quad s>0,\ 0\leq u\le  1.
\]
The following asymptotic expansions are known. 
As $s\searrow 0$ and  uniformly for $u\in [0,1)$ we have  
\begin{align}\label{eq asymptotic polylog}
&\Li(u,s) =\Gamma(1-u)s^{u-1}+\zeta(u)+O(s) \text{ and }
\\&
\Li_1(u,s)=
-\zeta'(u)+\Gamma'(1-u)s^{u-1}-\Gamma(1-u)s^{u-1}\log s
+O(s).    \nonumber
\end{align} 
The proof of (\ref{eq asymptotic polylog}) is similar to that of Proposition~\ref{prop asymptotic dynamical Li} (see \cite[Theorem VI.7]{flajolet2009analytic}). 

We assume that $(\return, \mu_{-\psi})$ satisfies $(W_\beta)$. We define the dynamical polylogarithm $D$ associated with  $(\rho,\mu_{-\psi})$ to be the formal series   
\[
D(s):=\sum_{l=1}^\infty \frac{a_le^{-sl }}{l^\mingrowth}, \text{ where $ a_l:=\frac{l^{1+\mingrowth} {\mu_{-\psi}}(\{\return=l\})}{c_\return\mingrowth}$}
.
\]

\begin{prop}\label{prop weak dynamical polylog}
Assume that $0<\beta<1$ and that $(\rho,\mu_{-\psi})$ satisfies
$(W_\beta)$. Then, as $s\searrow0$,
\[
D(s)\sim\Gamma(1-\beta)s^{\beta-1}.
\]
\end{prop}

\begin{proof}
Recall that by $(\mathrm{W}_{\beta})$ we have $A(N)\sim N$. By Abel
summation, for all $s>0$,
\[
D(s)-\Li(\beta,s)
=
\sum_{n=1}^{\infty}
\bigl(A(n)-n\bigr)
\left(
\frac{e^{-sn}}{n^{\beta}}
-
\frac{e^{-s(n+1)}}{(n+1)^{\beta}}
\right).
\]
Fix $\varepsilon>0$. For all sufficiently large $n$,
\[
|A(n)-n|\leq \varepsilon n.
\]
Hence, as $s\searrow0$,
\begin{align*}
|D(s)-\Li(\beta,s)|
&\leq
O_{\varepsilon}(1)
+
\varepsilon
\sum_{n=1}^{\infty}
n\left(
\frac{e^{-sn}}{n^{\beta}}
-
\frac{e^{-s(n+1)}}{(n+1)^{\beta}}
\right)\\
&=
O_{\varepsilon}(1)
+
\varepsilon\Li(\beta,s).
\end{align*}
Thus,
\[
D(s)\sim\Li(\beta,s).
\]
The assertion now follows from \eqref{eq asymptotic polylog}.
\end{proof}

We also define the Dirichlet series associated with   $(\rho,\mu_{-\psi})$  given by
\[
L(z):=\sum_{l=1}^\infty\frac{a_l}{l^{z}}.
\]
By Abel summation, for all \(N\geq 1\),
\begin{equation}\label{eq:abel}
\sum_{l=1}^{N}\frac{a_l}{l^z}
=
\frac{A(N)}{N^z}
+
z\int_1^N \frac{A(\lfloor x\rfloor)}{x^{z+1}}\,dx.
\end{equation}
Hence, by the definition of $(W_\beta)$, $L$ converges on $\{z\in\mathbb{C}:\operatorname{Re}(z)>1\}$. 

The next proposition shows that  if $(\return, \mu_{-\psi})$ satisfies $\W$, then  $L$ has a meromorphic extension.  
We denote by $\lfloor \cdot \rfloor$ the floor function.
\begin{prop}\label{prop extension}
Assume that $(\return,\mu_{-\psi})$ satisfies $\W$.  Then  the Dirichlet series $L$ associated with $(\return,\mu_{-\psi})$ admits a meromorphic
extension to the right half-plane $\{z\in\mathbb{C}:\text{Re}(z)>1-\error\}$ given by 
\begin{equation}
L(z)=\zeta(z)+h(z),\label{eq:func}
\end{equation}
where $h$ is  holomorphic on  $\{z\in\mathbb{C}:\text{Re}(z)>
1-\error \}$ and satisfies,  for every $\delta>0$, 
\begin{equation}\label{growth-h}  h(z)=O_\delta(|z|)\quad \text{ uniformly on } \{z\in\mathbb{C}:\text{Re}(z)>
1-\error+\delta \}.
\end{equation}
If moreover $\vartheta>1-\beta$, then  
\begin{equation}\label{constant-h}
L(\beta)=\frac{\secondorder}{\beta}.
\end{equation}

\end{prop}
\begin{proof}
Since  $(\return, \mu_{-\psi})$ satisfies $\W$, there exists a sequence of subpolynomial growth $\ell$ such that    
\begin{align}\label{eq cesaro}
A(N)=\sum_{k=1}^N a_k= N+O(N^{1-\error}\ell(N)),
\qquad N\to\infty.
\end{align}
First let $z\in\mathbb{C}$ with $\text{Re}(z)>1$. By Abel summation, for all $N\geq 1$  we have 
\[
\sum^{N}_{l=1}\frac{1}{l^{z}}{=}\frac{N}{N^{z}}+z\int^{N}_{1}\frac{\lfloor x\rfloor}{x^{z+1}}dx.
\]
Noting that $\text{Re}(z)>1$ and using {\eqref{eq cesaro}} and $\W$, we
obtain the desired functional equation (\ref{eq:func})
with 
\[
h(z):=z\int^{\infty}_{1}\frac{A(\lfloor x\rfloor)-\lfloor x\rfloor}{x^{z+1}}dx.
\]
{By \eqref{eq cesaro}} it follows that the integral in the definition of $h$ converges locally uniformly
on $\{z\in\mathbb{C}:\text{Re}(z)>
1-\error\}$.  Hence, $h$ is holomorphic
on $\{z\in\mathbb{C}:\text{Re}(z)>
1-\error\}$. Moreover, $h$ satisfies  \eqref{growth-h}.

To prove \eqref{constant-h}, we assume that $1-\error<\mingrowth$.
By Abel summation and \eqref{eq cesaro}, we obtain 
\begin{align*} 
&{h(\mingrowth)}=\mingrowth\int^{\infty}_{1}\frac{A(\lfloor x\rfloor)-\lfloor x\rfloor}{x^{1+\mingrowth}}dx
\\&=
\lim_{N\to\infty}\left(\sum_{l=1}^N\left(\frac{a_l}{l^\mingrowth}-\frac{1}{l^\mingrowth}\right)-\frac{1}{(N+1)^\mingrowth}\sum_{l=1}^N(a_l-1)\right)
=\lim_{N\to\infty}\sum_{l=1}^{N-1}\left(\frac{a_l}{l^\mingrowth}-\frac{1}{l^\mingrowth}\right)
.
\end{align*}
For each $\ell\in\mathbb N$, set
\[
S_\ell:=\frac{\mu_{-\psi}(\{\rho\geq\ell\})}{\beta c_\rho}.
\]
By the definition of $a_\ell$, we have
\[
\frac{a_\ell}{\ell^\beta}
=\frac{\ell\,\mu_{-\psi}(\{\rho=\ell\})}{\beta c_\rho}
=\ell(S_\ell-S_{\ell+1}).
\]
Hence, Abel summation and Proposition \ref{lem:tail}  imply
\[
\sum_{\ell=1}^{N-1}\frac{a_\ell}{\ell^\beta}
=\sum_{\ell=1}^{N}S_\ell-NS_{N}
=\sum_{\ell=1}^{N}S_\ell-\frac{N^{1-\beta}}{\beta}+o(1).
\]
Moreover, by the definition of $\secondorder$, 
\[
\sum^{N}_{\ell=1}S_{\ell}=\frac{1}{\beta c_{\rho}}\sum^{N-1}_{n=0}\mu_{-\psi}(\{\rho>n\})=\frac{N^{1-\beta}}{\beta(1-\beta)}+\frac{\secondorder}{\beta}+o(1).
\]
Consequently, 
\[
\sum^{{N-1}}_{\ell=1}\frac{a_{\ell}}{\ell^{\beta}}=\frac{N^{1-\beta}}{1-\beta}+\frac{\secondorder}{\beta}+o(1).
\]
Since 
\[
\sum^{{N-1}}_{\ell=1}\ell^{-\beta}=\frac{N^{1-\beta}}{1-\beta}+\zeta(\beta)+o(1),
\]
we obtain $h(\beta)=\secondorder/\beta-\zeta(\beta)$. The assertion in \eqref{constant-h}
follows from \eqref{eq:func}. 
\end{proof}

\begin{prop}\label{prop asymptotic dynamical Li}
Assume that $0<\mingrowth<1$ and that $(\return,\mu_{-\psi})$ satisfies $\W$.  
Then we have the following.
\begin{itemize}
 \item[(1)] If $\error>1-\mingrowth$, then for every
 $0<\varepsilon<\mingrowth+\error-1$ we have
 \begin{align}\label{eq strong expansion D 3}
    D(s)=\Gamma(1-\mingrowth)s^{\mingrowth-1}
    +\frac{\secondorder}{\mingrowth}
    +O_\varepsilon(s^{\varepsilon})
    \qquad \text{as } s\to 0.
 \end{align}
 \item[(2)] If $\error\leq 1-\mingrowth$, then for every
$0<\varepsilon<\error$ we have
\begin{align}\label{eq strong expansion D 2}
   D(s)=\Gamma(1-\mingrowth)s^{\mingrowth-1}
   +O_\varepsilon(s^{\mingrowth+\varepsilon-1})
   \qquad \text{as } s\to 0.
\end{align}
\end{itemize}
\end{prop}


\begin{proof}
  Since $L$ converges on  $\{z\in\mathbb{C}:\operatorname{Re}(z)>1\}$,   the Mellin transform  of $D$ is on the right half-plane $\text{Re}(z)> 1-\mingrowth$ given by 
    $D^*(z)=L(\mingrowth+z)\Gamma(z)$
      (see \cite[Lemma 2]{FLAJOLET19953}).
        Let $K>1-\mingrowth$. By the Mellin inversion theorem \cite[Theorem 2]{FLAJOLET19953}, for all $s>0$ we obtain 
\begin{align}\label{eq mellin inversion}
    D(s)=\frac{1}{2\pi i}\int _{K-i\infty}^{K+i\infty} L(\mingrowth+z) \Gamma(z)s^{-z} dz.
\end{align}
By the complex version of Stirling's formula  \cite[(27)]{FLAJOLET19953}, 
 there exists $\theta>0$ such that   
\begin{align}\label{eq stirling}
|\Gamma(z)|
=
O_{\eta,K}\!\left(e^{-\theta |\operatorname{Im} z|}\right),\quad |\operatorname{Im} z|\to\infty, \,\,\,-\error \le \operatorname{Re}(z)\le K.
\end{align}
By Proposition \ref{prop extension}, the function $L$ has a meromorphic extension to the right half-plane $\text{Re}(z)> 1-\error$, given by $L(z)=\zeta(z)+h(z)$. 
It is well known (see \cite[(28)]{FLAJOLET19953}) that there exists 
$\theta_1>0$ such that
\begin{align}
|\zeta(z)|
=
O_{\error}\left(|\operatorname{Im} z|^{\theta_1}\right),
\qquad
|\operatorname{Im} z|\to\infty,\;\;
\operatorname{Re}(z)\ge 1-\error.
\end{align}
Combining this with the estimate of $h$ in  \eqref{growth-h}, 
for each $0<\eta<\error$
 we obtain
\begin{align}\label{eq L}
|L(z)|
=
O_{\eta}\!\left(|\operatorname{Im} z|^{\theta_1+1}\right),
\qquad
|\operatorname{Im} z|\to\infty,\;\;
\operatorname{Re}(z)\ge 1-\eta.
\end{align}
 Hence, by \eqref{eq stirling}, for each
$1-\mingrowth-\error<\eta<K$ with
$\eta\notin\{0,1-\mingrowth\}$, we obtain
\begin{align}\label{eq vanish integral}
   & \lim_{|y|\to\infty}\int _{\eta+iy}^{K+iy}|L(\mingrowth+z)\Gamma(z)s^{-z}| dz
    =0
    \text{ and }
\\& 
\int ^{\eta+i\infty}_{\eta-i\infty}
|L(\beta+z)\Gamma (z) s^{-z}|
dz=O_\eta(s^{-\eta}).
\nonumber
\end{align}
By \eqref{eq:func}, we obtain the following:
\begin{itemize}
    \item[(1)] If $\error>1-\mingrowth$, then for every $s>0$, the function
$z\mapsto L(\mingrowth+z)\Gamma(z)s^{-z}$ has no poles other
than possibly those at $z=1-\mingrowth$ and $z=0$ in the
half-plane
$\{z\in\mathbb{C}:\operatorname{Re}(z)>1-\mingrowth-\error\}$,
with respective residues
$\Gamma(1-\mingrowth)s^{\mingrowth-1}$ and
$L(\mingrowth)=\secondorder/\mingrowth$,
where the last equality follows from Proposition
\ref{prop extension}.
    \item[(2)] If $\error\leq1-\mingrowth$, then for every $s>0$, the function $z\mapsto L(\mingrowth+z)\Gamma(z)s^{-z}$ has a unique pole at $z=1-\mingrowth$ in the half-plane $\{z\in\mathbb{C}:\operatorname{Re}(z)>1-\mingrowth-\error\}$, with residue $\Gamma(1-\mingrowth)s^{\mingrowth-1}$.
\end{itemize}
 Hence, by the residue theorem, \eqref{eq mellin inversion} and \eqref{eq vanish integral}, we obtain the desired result.
\end{proof}

\section{Proofs of the main results}\label{sec Proof of CMS theorems}
In this section we give proofs of the results in Section \ref{sec Main results for CMS}
and of Theorem~\ref{thm application}.
\subsection{Proof of Theorem \ref{thm:cms-1}}
 Since $p(1,0)=0$ by (N), the fundamental theorem of calculus and
Ruelle's formula \eqref{eq Ruelle} imply that, for each $s>0$, 
\begin{align}
p(1,s)=-\int^{s}_{0}\left(\int\rho\,d\mu_{1,r}\right)\,dr.\label{eq integral pressure}
\end{align}
\emph{Proof of (1).} By (\ref{eq estimate return uniform})
and \eqref{eq asymptotic polylog}, we obtain as $r\searrow0$, 
\begin{align}\label{eq thm:cms-1}
\int\rho\,d\mu_{1,r}\asymp\Li(\mingrowth,r)\sim
\Gamma(1-\mingrowth)r^{\mingrowth-1}  .    
\end{align}
Ruelle's formula \eqref{eq Ruelle}, \eqref{eq integral pressure} and \eqref{eq thm:cms-1} complete the proof of (1). 

\emph{Proof of (2), (3) and (4).}  By Lemma \ref{lemma differene measure}, we have as $r\searrow0$, 
\begin{align}\label{eq thm:cms-1 2}
\int\rho\,d\mu_{1,r}=c_{\rho}\mingrowth D(r)+O\left(\Li(\mingrowth,r)|p(1,r)|\right).    
\end{align}
By combining the assertion in (1) with 
 \eqref{eq asymptotic polylog}, we have, as $r\searrow0$,
\begin{equation}\label{eq:reminder1}   \Li(\mingrowth,r)|p(1,r)|\asymp r^{2\mingrowth-1}
\end{equation}
By Proposition~\ref{lem:tail} we have that $(T_\beta)$ implies $(W_\beta)   $ and $\T$ implies $\W$. Combining Proposition \ref{prop weak dynamical polylog} with  \eqref{eq integral pressure},   \eqref{eq thm:cms-1 2} and \eqref{eq:reminder1}  proves (2). Similarly, applying  Proposition \ref{prop asymptotic dynamical Li}, we obtain (3) and (4).
\qed

\subsection{Proof of Theorem \ref{s-asymp}}
\begin{lemma}\label{lemma deffirence integral return}
We have, as $t\nearrow1$, 
\[
\int \return d\mu_{t,s(t)}=\int \return d\mu_{1,s(t)}+
O(
\Li_1((1+\mingrowth)t-1,s(t))
(|1-t|+|p(1,s(t))|)
).
\]
\end{lemma}
\begin{proof}
By Lemma \ref{lemma differene measure} we have, as $t\nearrow1$, 
\begin{align*}
    &\left|\int \return d\mu_{t,s(t)}-\int \return d\mu_{1,s(t)}\right|\leq
    \sum_{l=1}^\infty 
    l
    |\mu_{t,s(t)}(\{\return =l\})-e^{-s(t)l}\mu_{1,0}(\{\return =l\})|
    \\&+\sum_{l=1}^\infty 
    l|e^{-s(t)l}\mu_{1,0}(\{\return =l\})
    -\mu_{1,s(t)}(\{\return =l\})
    |
    \ll
    \Li((1+\mingrowth)t-1,s(t))|p(1,s(t))|
    \\&+\Li_1((1+\mingrowth)t-1,s(t)) |1-t|+\Li(\mingrowth,s(t))|p(1,s(t))|.
\end{align*}
\end{proof}

\emph{Proof of Theorem \ref{s-asymp}}. \ Since $P(-t\psi-s(t)\rho)=0$, 
 the mean value theorem, Ruelle's formula \eqref{eq Ruelle},  Lemma \ref{lem:continuity_phi_integral} and Theorem \ref{thm:cms-1} (1)  
imply that, as $t\nearrow1$, 
\begin{equation}\label{eqlinear}
-p(1,s(t))=
    \int \psi d\mu_{-\psi}(1-t)(1+O(s(t)^{\mingrowth}\log s(t))+O(1-t)).
\end{equation}
By (\ref{eqlinear}) and Theorem \ref{thm:cms-1} (1),
we obtain
$s(t)^\mingrowth\asymp(1-t)$ if $\mingrowth<1$,
which yields 
\begin{align}\label{eq s(t) only asymptotic}
s(t)\asymp (1-t)^{1/\mingrowth}
.
\end{align}
Hence, we obtain, as $t \nearrow 1$,
\begin{align}\label{eq s and t}
    s(t)^{(1+\mingrowth)t-2} \sim s(t)^{(1+\mingrowth)-2}
    \asymp (1-t)^{\frac{\mingrowth-1}{\mingrowth}}
    \text{ if }\mingrowth<1
. 
\end{align}
By Lemma~\ref{lem:continuity_phi_integral}, \eqref{eq derivative s}, \eqref{eq estimate return uniform} and \eqref{eq asymptotic polylog}, 
we have, as $t \nearrow 1$, 
\begin{align}\label{eq:ruelle}
-\frac{1}{s'(t)}\asymp \int\rho\,d\mu_{t,s(t)} \asymp \Li((1+\mingrowth)t-1,s(t))\asymp s(t)^{(1+\mingrowth)t-2}
.  
\end{align}
Theorem \ref{s-asymp} (1) now follows from \eqref{eq s(t) only asymptotic}, \eqref{eq s and t} and \eqref{eq:ruelle}.

We will show Theorem \ref{s-asymp} (2). By \eqref{eqlinear} and  \eqref{eq s(t) only asymptotic}, we have $-p(1,s(t))\sim \int \psi d\mu_{-\psi}(1-t)(1+o(1))$ as $t\nearrow1$. Combining this with Theorem \ref{thm:cms-1} (2), we obtain, as $t\nearrow1$,
\begin{align}\label{eq s sim}
s(t)\sim \left(\frac{\int\psi d\mu_{-\psi}}{c_{\return}\Gamma(1-\mingrowth)}\right)^{1/\mingrowth}(1-t)^{1/\mingrowth}.
\end{align}
 By \eqref{eq derivative s}, Lemma \ref{lem:continuity_phi_integral}, Theorem \ref{thm:cms-1} (1), \eqref{eq s(t) only asymptotic} and \eqref{eq s and t}, we obtain as $t\nearrow1$,
\begin{equation}\label{derivative}
-s'(t)\int \rho\,d\mu_{t,s(t)}
=
\int \psi\,d\mu_{-\psi}
+O((1-t)(\log (1-t))).
\end{equation}
Recall that 
$s(t)^{(1+\mingrowth)t-2}\sim s(t)^{(1+\mingrowth)-2}$ as $t\nearrow1$ by \eqref{eq s and t}. Hence, by combining Lemma \ref{lemma deffirence integral return}
, Theorem \ref{thm:cms-1} (1) and Theorem \ref{s-asymp} (1), we obtain, 
as $t\nearrow1$, 
\begin{equation}\label{intapprox}
\int \return d\mu_{t,s(t)}=\int \return d\mu_{1,s(t)}+O((1-t)^{2-1/\mingrowth}\log (1-t))
.  
\end{equation}
By \eqref{derivative}, \eqref{intapprox}, \eqref{eq:ruelle}, Ruelle's formula \eqref{eq Ruelle}, Theorem \ref{thm:cms-1} (2) and \eqref{eq s sim}, we obtain, as $t\nearrow1$,  
 \[
 s'(t)\sim -\left(\frac{\int \psi d\mu_{-\psi}}{\beta^{\beta}c_\return\Gamma(1-\beta)}\right)^{1/\beta}(1-t)^{\frac{1-\beta}{\beta}}.
 \]
 
We now  turn to the proofs of Theorem \ref{s-asymp} (3) and (4).
We assume that $(\return,\mu_{-\psi})$ satisfies $\T$. 
Combining \eqref{eqlinear} with Theorem \ref{s-asymp} (1) and Theorem~\ref{thm:cms-1} (3) and (4), we obtain the following:
\begin{itemize}
\item If $1-\error<\mingrowth$ then for every $0<\epsilon <-(1-\mingrowth-\error)$ we have, as $t\nearrow1$,
\begin{align}\label{eq s case 2}
    \int \psi d\mu_{-\psi}(1-t)=&c_\return(\Gamma(1-\mingrowth)s(t)^\mingrowth+
   \secondorder s(t))
\\&+O_\epsilon(s(t)^{1+\epsilon})+O(s(t)^{2\mingrowth}\log s(t))\nonumber.
\end{align}
\item If $1-\error\geq \mingrowth$ then for every $1-\mingrowth-\error<\epsilon<1-\mingrowth$ we have,  as $t\nearrow1$, 
\begin{align}\label{eq s case 3}
        \int \psi d\mu_{-\psi}(1-t)=c_\return\Gamma(1-\mingrowth)s(t)^\mingrowth+O_\epsilon(s(t)^{1-\epsilon})+O(s(t)^{2\mingrowth}\log s(t)).
\end{align}
\end{itemize}
By \eqref{eq s case 2} and Theorem \ref{s-asymp} (1), if $1-\error<\mingrowth$ then we obtain, as $t\nearrow1$,
\[
s(t)=\left(\frac{\int \psi d\mu_{-\psi}}{c_\return\Gamma(1-\mingrowth)}\right)^{1/\mingrowth}(1-t)^{1/\mingrowth}
+O((1-t)^{2/\mingrowth-1})+O((1-t)^{1+1/\mingrowth}\log(1-t)).
\]
Thus, by   \eqref{eq s case 2} and Theorem \ref{s-asymp} (1), if $1-\error<\mingrowth$ then we obtain, as $t\nearrow1$,
\begin{align}\label{eq strong case 2 consequence s}
s(t)=&\left(\frac{\int \psi d\mu_{-\psi}}{c_\return\Gamma(1-\mingrowth)}\right)^{1/\mingrowth}(1-t)^{1/\mingrowth}
\\&
\bigg(
1
-
\frac{\secondorder}{\Gamma(1-\mingrowth)}\left(\frac{\int \psi d\mu_{-\psi}}{c_\return\Gamma(1-\mingrowth)}\right)^{1/\mingrowth-1}(1-t)^{1/\mingrowth-1}
+
O\left((1-t)^{2/\mingrowth-2}\right)\nonumber
\\&+O_\epsilon\left((1-t)^{\frac{1+\epsilon}{\mingrowth}-1}\right)
+O\left((1-t)\log (1-t)\right)
\bigg)^{1/\mingrowth}.    \nonumber
\end{align}
 
Theorem \ref{s-asymp} (3) follows from \eqref{eq strong case 2 consequence s}, Ruelle's formula \eqref{eq Ruelle},  \eqref{derivative}, \eqref{intapprox} and Theorem \ref{thm:cms-1} (3).
Theorem \ref{s-asymp} (4) follows from \eqref{eq s case 3}, Ruelle's formula \eqref{eq Ruelle},  \eqref{derivative}, \eqref{intapprox} and Theorem \ref{thm:cms-1} (4).
\qed

\begingroup
\subsection{Proof of Corollary \ref{cor:IL}}\label{sec proof of cor IL}
Recall that $s$ is real-analytic on $(-\infty,1)$ with $s''>0$. Let
$a_{\max}:=-\lim_{t\to-\infty}s'(t)$. By the inverse function theorem and
Theorem~\ref{s-asymp}(1), there exists a real-analytic function
$t:(0,a_{\max})\to(-\infty,1)$ satisfying
\[
 a=-s'(t(a)).
\]
In particular, $\lim_{a\searrow0}t(a)=1$. By \eqref{eq def s(t)}, \eqref{eq derivative s} and the variational principle for pressure
\cite[Theorem~17.3.4]{Urbanskinoninvertible}, the supremum in \eqref{eq def rate function}
is attained at $\mu_{t(a),s(t(a))}$. Hence, as in \cite[Section~5.3]{AJ26},
\begin{equation}
 \I(a)=a(1-t(a))-s(t(a))
 \quad\text{and}\quad
 \I'(a)=1-t(a). \label{eq rate formula}
\end{equation}
By Theorem~\ref{s-asymp}(1) we have, as $a\searrow0$,
\[
 a=-s'(t(a))\asymp(1-t(a))^{\frac{1-\beta}{\beta}},
 \quad\text{and thus}\quad
 1-t(a)\asymp a^{\frac{\beta}{1-\beta}}.
\]
Moreover, $\lim_{a\searrow0}\I(a)=0$.
By \eqref{eq rate formula} and the fundamental theorem of calculus, we obtain the first assertion.

Now assume that $(\rho,\mu_{-\psi})$ satisfies $(\mathrm{T}_\beta)$.
Then, by Theorem~\ref{s-asymp}(2), we obtain, as $a\searrow0$,
\[
 \I'(a)=1-t(a)\sim
 \left(\frac{\beta^\beta c_\rho\Gamma(1-\beta)}
 {\int\psi\,d\mu_{-\psi}}\right)^{\frac1{1-\beta}}
 a^{\frac{\beta}{1-\beta}}.
\]
The formula for $\I$ follows by the fundamental theorem of calculus.

Finally, assume that $\T$ holds with $\beta>1/2$ and $\vartheta>1-\beta$.
Since $2\beta>1$, \eqref{eq s case 2} and Theorem~\ref{s-asymp}(3) yield, as $a\searrow0$,
\begin{align*}
 (1-t(a))\int\psi\,d\mu_{-\psi}
 &=c_\rho\bigl(\Gamma(1-\beta)s(t(a))^\beta+\secondorder s(t(a))\bigr)+o(s(t(a))),\\
 \frac1a\int\psi\,d\mu_{-\psi}
 &=c_\rho\bigl(\beta\Gamma(1-\beta)s(t(a))^{\beta-1}+\secondorder\bigr)+o(1). 
\end{align*}
Subtracting $s(t(a))$ times the second equality from the first, we obtain by \eqref{eq rate formula}
\[
 \frac{\I(a)}a\int\psi\,d\mu_{-\psi}
 =(1-\beta)c_\rho\Gamma(1-\beta)s(t(a))^\beta+o(s(t(a))).
\]
Moreover, the second equality gives
\[
 s(t(a))^\beta=
 \left(\frac{\beta c_\rho\Gamma(1-\beta)a}{\int\psi\,d\mu_{-\psi}}\right)^{\frac{\beta}{1-\beta}}
 \left(1+\frac{\beta c_\rho \secondorder}{(1-\beta)\int\psi\,d\mu_{-\psi}}\,a+o(a)\right).
\]
Since $s(t(a))^{1-\beta}\asymp a$ by Theorem~\ref{s-asymp}(1), the third assertion follows.
The formulas for $\Ly$ follow immediately from the formulas for $\I$. \qed

\subsection{Proof of Theorem \ref{thm application}}\label{sec proof of thm application}
By Kac's formula, we have
\[
 \int\indupote\circ\Pi\,d\mu_{-\indupote\circ\Pi}
 =\int_Y\indupote\,dm=\int\psi\,dm.
\]
The desired pressure asymptotics follow from Theorem~\ref{s-asymp} and (S).
For all sufficiently small $a>0$, the rate function $\I$ associated with $\psi$
coincides with the variational rate function associated with
$(\rho\circ\Pi,\indupote\circ\Pi)$. Indeed, the proof in
\cite[Section~5.4]{AJ26} uses only (GMI2), (GMI3), (S), Abramov's formula and the
variational principle, and applies verbatim. Hence, the assertions for $\I$ and $\Ly$ follow
from Corollary~\ref{cor:IL}. \qed\par
\endgroup

\appendix
\section{}\label{appendix}
In this appendix, we provide proofs of
Lemma \ref{lemma differene measure} and Proposition \ref{lem:tail}, which were omitted
from the main text.


\emph{Proof of Lemma \ref{lemma differene measure}.}
For all $l\in\mathbb{N}$ and $a\in \xi (\CMS)$ we set $E_{l,a}:=\{e\in E: \return|_{[e]}=l, \xi|_{[e]}=a\}$. Then for all $l\in\mathbb{N}$ and $a\in \xi (\CMS)$ we have 
\[
\{\return=l,\xi=a\}=\bigcup_{e\in E_{l,a}} [e].
\]
For $e\in E$ we set $E_{A,e}:=\{\tau\in \CMS: A_{e,\tau_0}=1\}$.
By \eqref{conformal}, for all $l\in\mathbb{N}$, $a\in \xi (\CMS)$ and $(t,s)\in \Fin$ we have
\begin{align}\label{eq probability return l}
\mu_{t,s}(\{\rho=l, \xi=a\})
=
e^{-p(t,s)}e^{-sl}\sum_{e\in E_{l,a}}
\int_{E_{A,e}}
\Phi_{t,s}(e\tau)e^{-t\psi(e\tau)}
\,dm_{t,s}(\tau).
\end{align}
Therefore,  for all $l\in\mathbb{N}$, $a\in \xi (\CMS)$ and $(t,s)\in \Fin$ we obtain
\begin{align*}
&\mu_{t,s}(\{\rho=l,\xi=a\})-e^{-sl}\mu_{1,0}(\{\rho=l,\xi=a\})
\\
&=
e^{-sl} \sum_{e\in E_{l,a}}\Bigg(
\int_{E_{A,e}}
(\Phi_{t,s}-\Phi_{1,0})(e\tau)
e^{-p(t,s)}e^{-t\psi(e\tau)}
\,dm_{t,s}(\tau)
\\
&
+\int_{E_{A,e}}
\Phi_{1,0}(e\tau)e^{-p(t,s)}e^{-t\psi(e\tau)}
dm_{t,s}(\tau)-
\int_{E_{A,e}}
\Phi_{1,0}(e\tau)e^{-p(t,s)}e^{-t\psi(e\tau)}
dm_{1,0}(\tau)
\\
&
+\int_{E_{A,e}}
\Phi_{1,0}(e\tau)
\bigl(
e^{-p(t,s)}e^{-t\psi(e\tau)}
-
e^{-\psi(e\tau)}
\bigr)
\,dm_{1,0}(\tau)
\Bigg)
.
\end{align*}
Let $K\subset ((1+\mingrowth)^{-1},1]\times[0,\infty)$ be a compact set such that $(1,0)\in K$.
By  the bounded multiplicity of $\return$, $\CG$ and \eqref{eq uniform density bound}, there exists a constant $C>0$ such that for all $l\in\mathbb{N}$, $a\in \xi(\CMS)$ and $(t,s)\in K$ we have
\begin{align}\label{eq pr difference 1}
&\left|
\mu_{t,s}(\{\rho=l,\xi=a\})-e^{-sl}\mu_{1,0}(\{\rho=l,\xi=a\})
\right|
\le
Ce^{-sl}\Bigg(
l^{-(1+a)t}\|\Phi_{t,s}-\Phi_{1,0}\|_{\Holderexponent}
\nonumber
\\
&
+
l^{-(1+a)t}\|m_{1,0}-m_{t,s}\|_{\Holderexponent}^*+
\sup_{\tau\in \{\return=l,\xi=a\}}
\left|
e^{-p(t,s)}e^{-t\psi(\tau)}-e^{-\psi(\tau)}
\right|
\Bigg).
\end{align}
By Proposition \ref{prop convergence speed of phi and m} and $\CG$, there exists a constant $C_1>0$ such that for all $l\in\mathbb{N}$, $a\in \xi(\CMS)$ and $(t,s)\in K$ we have
{\begin{align}\label{eq pr difference 2}
&l^{-(1+a)t}(\|\Phi_{t,s}-\Phi_{1,0}\|_{\Holderexponent}
+\|m_{1,0}-m_{t,s}\|_{\Holderexponent}^*)
\leq C_1
l^{-(1+a)t}
\left(
|1-t|+|p(1,s)|
\right).
\end{align}}
By the mean value theorem and $\CG$,  there exists a constant $C_2>1$ such that for all $l\in\mathbb{N}$, $a\in \xi(\CMS)$ and $(t,s)\in K$ we have 
\[
\sup_{\tau\in \{\return=l,\xi=a\}}|e^{-p(t,s)}-1|e^{-t\psi(\tau)}\leq C_2 (|p(t,s)-p(1,s)|+|p(1,s)|)l^{-(1+a)t}.
\]
Moreover, by  using Ruelle's formula \eqref{eq Ruelle}, and then (UE), $\CG$ and \eqref{eq uniform gibbs}, there exists a constant $C_3>1$ such that  for all $l\in\mathbb{N}$, $a\in \xi(\CMS)$ and $(t,s)\in K$ we have 
\[
\left|\frac{\partial}{\partial t}p(t,s)\right|=\int \psi d\mu_{t,s}\leq C_3 \sum_{l=1}^\infty \frac{(1+\log l)e^{-s l}}{l^{(1+\mingrowth)t}}\leq C_3^2.
\]
Therefore, by the mean value theorem, these estimates imply that  for all $l\in\mathbb{N}$, $a\in \xi(\CMS)$ and $(t,s)\in K$ we have 
\begin{align}\label{eq convergence pressure t}
\sup_{\tau\in \{\return=l,\xi=a\}}|e^{-p(t,s)}-1|e^{-t\psi(\tau)}\leq C_2C_3^2 (|1-t|+|p(1,s)|)l^{-(1+a)t}.
\end{align}
By the mean value theorem, for all $\tau \in \CMS$  and $t \in [0,1]$ we have
\[
\left|e^{-t\psi(\tau)}-e^{-\psi(\tau)}\right|
\le 
\sup_{v\in (t,1)}
e^{-v\psi(\tau)}|\psi(\tau)||1-t|.
\]
Thus, by $\CG$, there exists a constant $C_4>0$ such that  for all $l\in\mathbb{N}$, $a\in \xi(\CMS)$ and $(t,s)\in K$ we have 
\[
\sup_{\tau\in \{\return=l,\xi=a\}}\left|e^{-t\psi(\tau)}-e^{-\psi(\tau)}\right|
\leq C_4
l^{-(1+a)t}({1+}\log l)|1-t|.
\]
Combining this with \eqref{eq pr difference 1}, \eqref{eq pr difference 2}  and \eqref{eq convergence pressure t}, we obtain the desired result.
\qed





\emph{Proof of Proposition \ref{lem:tail}.}
By Abel  summation,
\begin{align}\label{eq abel AN}
A({N}) & =\frac{1}{c_{\rho}\mingrowth}-\frac{N^{1+\mingrowth}}{c_{\rho}\mingrowth}\mu_{-\psi}(\{\rho>N\})
\\
 & 
 \quad
 +\frac{1}{c_{\rho}\mingrowth}\sum^{N-1}_{n=1}\mu_{-\psi}(\{\rho>n\})\bigl((n+1)^{1+\mingrowth}-n^{1+\mingrowth}\bigr).\nonumber
\end{align}
We first verify that $\T$ implies $\W$.
Since $(n+1)^{1+\mingrowth}-n^{1+\mingrowth}=(1+\mingrowth)n^{1+\mingrowth}(n^{-1}+O(n^{-2}))$ as $n\to\infty$, and $(\return,\mu_{-\psi})$ satisfies $\T$, we
obtain 
\begin{align*}
&A({N})  =\frac{1}{c_{\rho}\mingrowth}-\frac{N^{1+\mingrowth}}{c_{\rho}\mingrowth}\left(c_{\rho}N^{-\mingrowth}+O\!\left(N^{-\mingrowth-\error}\ell(N)\right)\right)\\
 & +\frac{1}{c_{\rho}\mingrowth}\sum^{N-1}_{n=1}\left(c_{\rho}n^{-\mingrowth}+O\!\left(n^{-\mingrowth-\error}\ell(n)\right)\right)(1+\mingrowth)n^{1+\mingrowth}(n^{-1}+O(n^{-2}))
 \\
 &
 =\frac{1}{c_{\rho}\mingrowth}-\frac{N}{\mingrowth}+O\!\left(N^{1-\error}\ell(N)\right)
 +\left(1+\frac{1}{\mingrowth}\right)(N-1)+O(\log N)+O\!\left(\sum^{N-1}_{n=1}n^{-\error}\ell(n)\right)\\
 & = N+O\!\left(N^{1-\error}\ell(N)\right)+O(\log N)+O\!\left(\sum^{N-1}_{n=1}n^{-\error}\ell(n)\right).
\end{align*}
Since 
\[
\sum^{N-1}_{n=1}n^{-\error}\ell(n)=O\!\left(N^{1-\error}\widetilde{\ell}(N)\right)
\]
for a sequence $\widetilde{\ell}$ of subpolynomial growth, it follows
that 
\[
A({N})= N+O(\log N)+O\!\left(N^{1-\error}\widetilde{\ell}(N)\right),
\]
which is $\W$.    

We set
\[
B(N):=A(N)-N=\sum_{n=1}^N(a_n-1).
\]
By Abel summation, we have
\begin{align}\label{eq converse tail}
\sum_{n=N+1}^{\infty}\frac{a_n-1}{n^{1+\beta}}
={}&-\frac{B(N)}{(N+1)^{1+\beta}}+\sum_{n=N+1}^{\infty}B(n)
\left(
\frac{1}{n^{1+\beta}}
-\frac{1}{(n+1)^{1+\beta}}
\right).
\end{align}
Assume that $\W$ holds.
Then, for every $\varepsilon>0$, we have
\[
B(N)=O_\varepsilon(N^{1-\vartheta+\varepsilon}).
\]
Hence, by \eqref{eq converse tail}, for every
$0<\varepsilon<\beta+\vartheta$,
\begin{align*}
\left|
\sum_{n=N+1}^{\infty}\frac{a_n-1}{n^{1+\beta}}
\right|
\ll
N^{-\beta-\vartheta+\varepsilon}
+\sum_{n=N+1}^{\infty}
n^{-1-\beta-\vartheta+\varepsilon}=O_\varepsilon(N^{-\beta-\vartheta+\varepsilon}).
\end{align*}
Since $0<\vartheta\leq1$, we obtain
\begin{align*}
&\mu_{-\psi}(\{\rho>N\})
=c_\rho\beta\sum_{n=N+1}^{\infty}
\frac{a_n}{n^{1+\beta}}=c_\rho\beta\sum_{n=N+1}^{\infty}
\frac{1}{n^{1+\beta}}
+O_\varepsilon(N^{-\beta-\vartheta+\varepsilon})\\
&=c_\rho N^{-\beta}
+O_\varepsilon(N^{-\beta-\vartheta+\varepsilon}).
\end{align*}
Consequently, the sequence
\[
\widetilde\ell(N):=
N^{\beta+\vartheta}
\left|
\mu_{-\psi}(\{\rho>N\})-c_\rho N^{-\beta}
\right|
\]
is of subpolynomial growth, and hence $\T$ holds.

Next, we verify that $(T_\beta)$ implies $(W_\beta)$. Since $(n+1)^{1+\mingrowth}-n^{1+\mingrowth}=(1+\mingrowth)n^{1+\mingrowth}(n^{-1}+O(n^{-2}))$ as $n\to\infty$, \eqref{eq abel AN} and $(T_\beta)$ imply that, as $N\to \infty$, 
\begin{align*}
&\frac{A(N)}{N}
=-\frac{N^\mingrowth\mu_{-\psi}(\{\return>N\})}{c_\return\mingrowth }+\frac{1+\mingrowth}{c_\return\mingrowth N}\sum_{n=1}^{N-1}n^\mingrowth\mu_{-\psi}(\{\return>n\} )+o(1)
\\&\sim -\frac{1}{\mingrowth}+\frac{1}{\beta}+1=1,
\end{align*}
which is $(W_\beta)$.

Assume next that $(W_\beta)$ holds.
Then $B(N)=o(N)$.
Thus, by \eqref{eq converse tail}, for every
$\varepsilon>0$ and all sufficiently large $N$,
\begin{align*}
\left|
\sum_{n=N+1}^{\infty}\frac{a_n-1}{n^{1+\beta}}
\right|
&\ll\varepsilon
\left(
N^{-\beta}
+\sum_{n=N+1}^{\infty}n^{-1-\beta}
\right)\ll\varepsilon N^{-\beta}.
\end{align*}
Since $\varepsilon>0$ is arbitrary, we obtain
\[
\sum_{n=N+1}^{\infty}\frac{a_n-1}{n^{1+\beta}}
=o(N^{-\beta}).
\]
Consequently,
\begin{align*}
\mu_{-\psi}(\{\rho>N\})
=c_\rho\beta\sum_{n=N+1}^{\infty}
\frac{a_n}{n^{1+\beta}}=c_\rho\beta\sum_{n=N+1}^{\infty}
\frac{1}{n^{1+\beta}}+o(N^{-\beta})\sim c_\rho N^{-\beta}.
\end{align*}
Thus, $(T_\beta)$ holds.
\qed


\end{document}